\documentclass[11pt,a4paper,reqno]{amsart}

\usepackage[T1]{fontenc}
\usepackage{lmodern}
\usepackage[english]{babel}
\usepackage{amssymb}
\usepackage[a4paper,hmargin=27mm,vmargin=24mm,includehead]{geometry}
\usepackage[expansion=false]{microtype}
\usepackage[hidelinks]{hyperref}
\hypersetup{
	pdftitle={An Exponential Sum Approach to the Bateman-Horn Conjecture},
	pdfauthor={Xinhang Ji},
	pdfkeywords={Bateman-Horn conjecture, exponential sums, singular series, sieve methods},
	bookmarksnumbered=true
}

\numberwithin{equation}{section}
\newtheorem{theorem}{Theorem}[section]
\newtheorem{lemma}[theorem]{Lemma}
\newtheorem{proposition}[theorem]{Proposition}
\DeclareMathOperator{\Res}{Res}
\DeclareMathOperator{\singsupp}{sing\,supp}
\newcommand{\ZZ}{\mathbb{Z}}
\newcommand{\QQ}{\mathbb{Q}}
\newcommand{\RR}{\mathbb{R}}
\newcommand{\TT}{\mathbb{T}}
\newcommand{\ind}{\mathbf{1}}
\newcommand{\Sp}{\mathfrak{S}_P}
\newcommand{\sumred}[1]{\sum_{\substack{1\le a\le #1\\(a,#1)=1}}}
\allowdisplaybreaks[1]

\title{An Exponential Sum Theory of the\\ Bateman--Horn Conjecture}
\author{Xinhang Ji}

\begin{document}
	
	\begin{abstract}
		Let \(P\in\ZZ[x]\) be nonconstant, with no fixed prime divisor and
		\(r\) distinct irreducible factors over \(\QQ\). We construct an
		exponential sum with rational frequencies and evaluate it at every
		integer \(n\) with \(P(n)\ne0\). Summed in order of increasing
		denominator, the series has a finite positive limit exactly when
		\(P(n)\) has \(r\) distinct prime divisors. For simultaneous prime values, the
		truncated sums yield an upper bound of the order predicted by
		Bateman--Horn. We characterize the conjectured
		asymptotic by an interchange of limits. For \(x^2+1\), localized sums
		on the circle give separate criteria for the infinitude of prime
		values and for the full asymptotic formula.
	\end{abstract}
	
	\maketitle
	
	\section{Introduction}\label{sec:intro}
	
	The Bateman--Horn conjecture~\cite{BH} predicts how often a family
	of irreducible polynomials takes prime values simultaneously. We study
	this question through a singular series whose frequencies are rational.
	Its coefficients are exponential sums over the roots of a polynomial
	modulo each denominator. To evaluate the series at an integer
	\(n\), we compare the factorization of \(P\) over \(\QQ\) with
	the prime factorization of the integer \(P(n)\).
	
	Write \(e(t)=\exp(2\pi i t)\). For a nonzero integer \(m\), let
	\(\omega(m)\) denote the number of distinct prime divisors of \(m\),
	with \(\omega(\pm1)=0\). Throughout, \(p\) denotes a prime, \(\mu\)
	is the M\"obius function, and an empty product is equal to \(1\).
	
	\begin{theorem}\label{thm:main}
		Let \(P\in\ZZ[x]\) be a nonconstant polynomial with no fixed prime
		divisor. Suppose that \(P\) has \(r\) distinct irreducible factors
		in \(\QQ[x]\). Put
		\[
		\rho(p)=\#\{b\bmod p:P(b)\equiv0\pmod p\},\qquad
		\varphi_P(q)=\#\{b\bmod q:(P(b),q)=1\},
		\]
		and define
		\[
		C_P=\prod_p\left(1-\frac{\rho(p)}p\right)
		\left(1-\frac1p\right)^{-r},
		\]
		where the primes are taken in increasing order. For a reduced fraction
		\(a/q\) with \(q\ge1\), define
		\begin{equation}\label{eq:f}
			f(a,q)=\frac{\mu(q)}{\varphi_P(q)}
			\sum_{\substack{1\le b\le q\\ P(b)\equiv0\pmod q}}
			e\left(-\frac{ab}{q}\right).
		\end{equation}
		Let
		\begin{equation}\label{eq:S}
			\mathfrak S(n)=\lim_{Q\to\infty}\sum_{1\le q\le Q}
			\sumred{q} f(a,q)e\left(\frac{an}{q}\right).
		\end{equation}
		Then for every integer \(n\) with \(P(n)\ne0\),
		\[
		\mathfrak S(n)=
		\begin{cases}
			+\infty,&\omega(P(n))<r,\\[4pt]
			C_P^{-1}\displaystyle\prod_{p\mid P(n)}
			\left[\left(1-\dfrac{\rho(p)}p\right)\log p\right],
			&\omega(P(n))=r,\\[7pt]
			0,&\omega(P(n))>r.
		\end{cases}
		\]
	\end{theorem}
	
	The order of summation in~\eqref{eq:S} is part of the definition.
	We first sum over the numerators for each fixed denominator and write
	\[
	A_P(q,n)=\sumred{q}f(a,q)e\left(\frac{an}{q}\right).
	\]
	When we need to specify the polynomial, we write \(f_P\) and \(\Sp\)
	for \(f\) and \(\mathfrak S\), respectively.
	
	Section~\ref{sec:proof} proves Theorem~\ref{thm:main}.
	Section~\ref{sec:examples} examines the case \(\omega(P(n))=r\)
	and gives an upper bound of the conjectured order for the number of
	simultaneous prime values. In Section~\ref{sec:discussion}
	we study the rational frequencies of the series, relate an interchange
	of limits to prime counting, and investigate the case \(P(x)=x^2+1\)
	by Fourier analysis on the circle.
	
	\section{Proof of the main theorem}\label{sec:proof}
	
	\subsection{Local factors and truncation by denominator}
	
	Let \(P\) be as in Theorem~\ref{thm:main}. We allow repeated factors,
	so \(r\) counts only the distinct irreducible factors of \(P\) in
	\(\QQ[x]\). For each prime \(p\) and positive integer \(q\), put
	\[
	u_p=\frac{\rho(p)}{p-\rho(p)},\qquad
	g(q)=\mu^2(q)\prod_{p\mid q}u_p.
	\]
	For \(Q\ge1\), write
	\[
	G(Q)=\sum_{q\le Q}g(q),\qquad
	S_Q(n)=\sum_{q\le Q}A_P(q,n).
	\]
	By~\eqref{eq:S}, it suffices to determine the limit of \(S_Q(n)\)
	as \(Q\to\infty\). We use the Ramanujan sum
	\[
	c_q(h)=\sumred{q}e\left(\frac{ah}{q}\right).
	\]
	For background on Ramanujan sums and series, see
	Hardy~\cite{Hardy} and Murty~\cite{Murty}.
	
	\begin{lemma}\label{lem:A}
		For every integer \(n\), the function \(q\mapsto A_P(q,n)\) is
		multiplicative and vanishes unless \(q\) is squarefree. For each prime
		\(p\),
		\[
		A_P(p,n)=\frac{\rho(p)-p\ind_{p\mid P(n)}}{p-\rho(p)}
		=\begin{cases}
			-1,  & p\mid P(n),\\
			u_p, & p\nmid P(n).
		\end{cases}
		\]
	\end{lemma}
	
	\begin{proof}
		Since \(P\) has no fixed prime divisor, the Chinese remainder theorem gives
		\[
		\varphi_P(q)=q\prod_{p\mid q}\left(1-\frac{\rho(p)}p\right)>0.
		\]
		Substituting~\eqref{eq:f} into the definition of \(A_P(q,n)\) and
		summing over \(a\) first, we obtain
		\[
		A_P(q,n)=\frac{\mu(q)}{\varphi_P(q)}
		\sum_{\substack{b\bmod q\\ P(b)\equiv0\pmod q}}c_q(n-b).
		\]
		If \((u,v)=1\), the roots modulo \(uv\) correspond bijectively to
		pairs of roots modulo \(u\) and \(v\), and
		\(c_{uv}(h)=c_u(h)c_v(h)\). Together with the multiplicativity of
		\(\mu\) and \(\varphi_P\), this proves the first assertion. The
		factor \(\mu(q)\) eliminates all nonsquarefree denominators. For
		\(q=p\), the formula follows from \(c_p(h)=p\ind_{p\mid h}-1\).
	\end{proof}
	
	For a positive integer \(D\) and a real number \(x>0\), set
	\[
	G_D(x)=\sum_{\substack{q\le x\\(q,D)=1}}g(q),
	\qquad G_1(x)=G(x).
	\]
	We take \(G_D(x)=0\) when \(x<1\). Fix an integer \(n\) with
	\(P(n)\ne0\), and put
	\[
	D=\prod_{p\mid P(n)}p,\qquad k=\omega(P(n)).
	\]
	For each squarefree \(q\), write \(q=dm\) with \(d=(q,D)\).
	Then \(d\mid D\), \((m,D)=1\), and Lemma~\ref{lem:A} gives
	\(A_P(q,n)=\mu(d)g(m)\). Thus, for every \(Q\ge1\),
	\begin{equation}\label{eq:cutoff}
		S_Q(n)=\sum_{d\mid D}\mu(d)G_D(Q/d).
	\end{equation}
	If \(G_D(x)\) is a polynomial in \(\log x\) up to an error tending
	to zero, then~\eqref{eq:cutoff} reduces the evaluation of \(S_Q(n)\)
	to a finite difference of order \(k\) of that polynomial.
	
	\subsection{Euler products and the leading coefficient}
	
	For real \(s>0\), define
	\begin{equation}\label{eq:B}
		B_P(s)=\sum_{q\ge1}\frac{g(q)}{q^s}
		=\prod_p(1+u_pp^{-s}),\qquad
		L_{P,p}(n;s)=1+p^{-s}A_P(p,n).
	\end{equation}
	Since \(\rho(p)\le\deg P\), we have \(u_p\le 2\deg P/p\) whenever
	\(p>2\deg P\). Hence the series converges absolutely. For \(P(n)\ne0\),
	introduce the auxiliary Dirichlet series
	\[
	\mathfrak S(n;s)=\Sp(n;s)=\sum_{q\ge1}\frac{A_P(q,n)}{q^s}.
	\]
	As \(A_P(p,n)\) differs from \(u_p\) at only finitely many primes,
	this series also converges absolutely, and
	\begin{equation}\label{eq:euler}
		\Sp(n;s)=\prod_p L_{P,p}(n;s)
		=B_P(s)\prod_{p\mid P(n)}\frac{1-p^{-s}}{1+u_pp^{-s}}.
	\end{equation}
	In particular, \(0<\Sp(n;s)\le B_P(s)\).
	
	\begin{lemma}\label{lem:B}
		The product defining \(C_P\), taken in increasing order of the primes,
		converges to a positive number, and
		\[
		\lim_{s\to0^+}s^rB_P(s)=C_P^{-1}.
		\]
	\end{lemma}
	
	\begin{proof}
		Let \(F_1,\ldots,F_r\) be the distinct primitive irreducible factors
		of \(P\). If \(F_j\) has degree \(d_j\) and leading coefficient \(a_j\),
		put
		\[
		H_j(x)=a_j^{d_j-1}F_j(x/a_j).
		\]
		Then \(H_j\) is a monic irreducible polynomial in \(\ZZ[x]\).
		For \(p\nmid a_j\), the polynomials \(H_j\) and \(F_j\) have the
		same number of roots modulo \(p\). By the Mertens theorem for number
		fields, the series \(\sum_p(\rho_{H_j}(p)-1)/p\) converges
		\cite[Lemma~5.3.5]{AFG}. Repeated factors do not affect the root set,
		and two distinct factors can have a common root modulo \(p\) only if
		\(p\) divides their resultant. It follows that the series
		\begin{equation}\label{eq:rootseries}
			\sum_p\frac{\rho(p)-r}{p}
		\end{equation}
		converges when the primes are taken in increasing order. The logarithm
		of the local factor of \(C_P\) is \((r-\rho(p))/p+O_P(p^{-2})\).
		Since every local factor is positive, \(0<C_P<\infty\).
		
		For all sufficiently large \(p\), uniformly in \(0\le s\le1\),
		\[
		\log(1+u_pp^{-s})+r\log(1-p^{-1-s})
		=\frac{\rho(p)-r}{p^{1+s}}+O_P(p^{-2}).
		\]
		By~\eqref{eq:rootseries} and partial summation, the sum of the main
		terms on the right tends to the sum in~\eqref{eq:rootseries} as
		\(s\to0^+\). The error terms are uniformly absolutely summable. Thus
		\[
		\lim_{s\to0^+}B_P(s)\zeta(1+s)^{-r}
		=\prod_p(1+u_p)(1-1/p)^r=C_P^{-1}.
		\]
		The result follows from \(s\zeta(1+s)\to1\).
	\end{proof}
	
	\subsection{Partial sums with a coprimality condition}
	
	\begin{lemma}\label{lem:GD}
		For each fixed positive integer \(D\), there exist a real polynomial
		\(R_D\) of degree \(r\) and a constant \(\delta>0\) such that
		\[
		G_D(x)=R_D(\log x)+O_{P,D}(x^{-\delta})
		\qquad (x\to\infty).
		\]
		Write \([t^j]R_D(t)\) for the coefficient of \(t^j\) in \(R_D(t)\).
		The leading coefficient is
		\[
		[t^r]R_D(t)=\frac{1}{r!\,C_P}
		\prod_{p\mid D}\left(1-\frac{\rho(p)}p\right).
		\]
	\end{lemma}
	
	\begin{proof}
		With \(H_j\) as in the proof of Lemma~\ref{lem:B}, let
		\(K_j=\QQ[x]/(H_j)\). Denote by \(A_j(m)\) the number of nonzero
		integral ideals of \(K_j\) of norm \(m\), and by \(\kappa_j\) the
		residue of \(\zeta_{K_j}(z)\) at \(z=1\). The ideal counting theorem
		for number fields~\cite[Corollary~2]{Debaene} gives
		\[
		\sum_{m\le x}A_j(m)=\kappa_j x+O_{K_j}(x^{1-1/d_j}).
		\]
		Put \(b_j(m)=A_j(m)/m\). Partial summation yields
		\[
		\sum_{m\le x}b_j(m)=\kappa_j\log x+\beta_j+O_{K_j}(x^{-1/d_j})
		\]
		for some constant \(\beta_j\). For \(s>0\), we have
		\[
		\zeta_{K_j}(1+s)
		=\sum_{m\ge1}\frac{b_j(m)}{m^s}
		=\prod_{\mathfrak p\subset\mathcal O_{K_j}}
		\bigl(1-(\mathrm N\mathfrak p)^{-1-s}\bigr)^{-1},
		\]
		where the product runs over the nonzero prime ideals of \(K_j\)
		and \(\mathrm N\mathfrak p\) denotes the absolute norm.
		
		We first show that expansions of this form are preserved under
		Dirichlet convolution of nonnegative sequences. Suppose that \(a\)
		and \(b\) are nonnegative sequences and that, for some \(\eta>0\),
		\[
		\begin{aligned}
			A(x)&=\sum_{m\le x}a(m)=U(\log x)+O(x^{-\eta}),\\
			B(x)&=\sum_{m\le x}b(m)=V(\log x)+O(x^{-\eta}),
		\end{aligned}
		\]
		where \(U\) and \(V\) are polynomials. For each fixed integer
		\(\ell\ge0\), partial summation gives a polynomial \(U_\ell\) such that
		\[
		\sum_{m\le y}a(m)(\log m)^\ell
		=U_\ell(\log y)+O_\ell(y^{-\eta/2}).
		\]
		Indeed, for \(\ell=0\) we take \(U_0=U\). For \(\ell\ge1\), the error
		term in \(A\) contributes a constant and a tail to the partial
		summation integral. The tail is bounded by a constant multiple of
		\(\int_y^\infty t^{-1-\eta}(\log t)^{\ell-1}\,dt\). The same argument
		applies to \(b\).
		
		Set \(y=\sqrt x\). The Dirichlet hyperbola method gives
		\[
		\sum_{mn\le x}a(m)b(n)
		=\sum_{m\le y}a(m)B(x/m)
		+\sum_{n\le y}b(n)A(x/n)-A(y)B(y).
		\]
		Replacing \(B(x/m)\) in the first sum by \(V(\log x-\log m)\)
		introduces a total error of \(O(x^{-\eta/2}A(y))\). We expand the
		polynomial and apply the weighted partial sum estimate above to each
		power of \(\log m\). The other two terms are treated similarly.
		Since \(\log y=\tfrac12\log x\), a reduction in the exponent of the
		error term absorbs all powers of the logarithm. The left-hand side
		is therefore a polynomial in \(\log x\) up to an error
		\(O(x^{-\eta'})\) for some \(\eta'>0\). By induction, for
		\(b=b_1*\cdots*b_r\) there are a polynomial \(V_0\) and a number
		\(\eta_0>0\) such that
		\[
		\sum_{m\le x}b(m)=V_0(\log x)+O_P(x^{-\eta_0}).
		\]
		
		We next compare the Dirichlet series associated with \(G_D\) to
		that of this convolution. For real \(s>0\), write
		\[
		\begin{aligned}
			B_{P,D}(s)
			&:=\sum_{\substack{q\ge1\\(q,D)=1}}\frac{g(q)}{q^s}
			=\prod_{p\nmid D}(1+u_pp^{-s})\\
			&=\mathcal H_D(s)\prod_{j=1}^r\zeta_{K_j}(1+s).
		\end{aligned}
		\]
		For \(\mathfrak p\mid p\), let \(f_{\mathfrak p}\) denote the
		residue degree, so that \(\mathrm N\mathfrak p=p^{f_{\mathfrak p}}\).
		The local factor of \(\mathcal H_D(s)\) at \(p\) is
		\(W_{D,p}(p^{-s})\), where
		\[
		W_{D,p}(z)=\bigl(1+\ind_{p\nmid D}u_pz\bigr)
		\prod_{j=1}^r\prod_{\substack{\mathfrak p\mid p\\
				\mathfrak p\subset\mathcal O_{K_j}}}
		\left(1-\frac{z^{f_{\mathfrak p}}}{p^{f_{\mathfrak p}}}\right).
		\]
		For all but finitely many primes \(p\), Dedekind's factorization
		theorem implies that the total number of prime ideals of residue
		degree one above \(p\), counted over all the fields \(K_j\), is
		exactly \(\rho(p)\)~\cite[Corollary~5.2.5]{AFG}. For sufficiently
		large \(p\), the linear coefficient of \(W_{D,p}\) is therefore
		\(u_p-\rho(p)/p=O_P(p^{-2})\). For \(\ell\ge2\), the coefficient
		of \(z^\ell\) is \(O_P(p^{-\ell})\), and the degrees of the
		\(W_{D,p}\) are uniformly bounded. Hence
		\[
		\sum_p\sum_{\ell\ge1}
		\bigl|[z^\ell]W_{D,p}(z)\bigr|p^{\ell/4}<\infty.
		\]
		Expanding the Euler product gives
		\[
		\mathcal H_D(s)=\sum_{m\ge1}\frac{h_D(m)}{m^s},
		\qquad \sum_{m\ge1}|h_D(m)|m^{1/4}<\infty.
		\]
		Comparison of coefficients yields
		\(g(q)\ind_{(q,D)=1}=(h_D*b)(q)\). Choose
		\(0<\delta<\min\{\eta_0,1/4\}\). Then
		\[
		\begin{aligned}
			G_D(x)
			&=\sum_{m\le x}h_D(m)\sum_{\ell\le x/m}b(\ell)\\
			&=\sum_{m\le x}h_D(m)V_0(\log x-\log m)
			+O_{P,D}(x^{-\delta}).
		\end{aligned}
		\]
		For \(m>x\), we have
		\(\lvert V_0(\log x-\log m)\rvert\ll_{P,\delta}(m/x)^\delta\).
		Thus we may extend the main sum to all \(m\ge1\) with an error
		of the same order. This gives the polynomial
		\[
		R_D(t)=\sum_{m\ge1}h_D(m)V_0(t-\log m),
		\]
		each of whose coefficients is given by an absolutely convergent series.
		
		To find the degree and leading coefficient, write
		\(R_D(t)=\sum_{j=0}^{J}c_jt^j\). By partial summation, as \(s\to0^+\),
		\[
		B_{P,D}(s)=s\int_1^\infty G_D(x)x^{-1-s}\,dx
		=\sum_{j=0}^{J}c_j j!\,s^{-j}+O_{P,D}(s).
		\]
		On the other hand, Lemma~\ref{lem:B} gives
		\[
		\begin{aligned}
			\lim_{s\to0^+}s^rB_{P,D}(s)
			&=\lim_{s\to0^+}s^rB_P(s)
			\prod_{p\mid D}(1+u_pp^{-s})^{-1}\\
			&=C_P^{-1}\prod_{p\mid D}\left(1-\frac{\rho(p)}p\right)>0.
		\end{aligned}
		\]
		Comparing the two expressions proves that \(\deg R_D=r\) and gives
		the stated value of \(c_r\).
	\end{proof}
	
	\subsection{Finite differences of the partial sums}
	
	\begin{proof}[Proof of Theorem~\ref{thm:main}]
		Fix \(n\) with \(P(n)\ne0\), and let
		\(D=\prod_{p\mid P(n)}p\) and \(k=\omega(P(n))\).
		For real \(h>0\), define the difference operator
		\[
		\nabla_h R(t)=R(t)-R(t-h).
		\]
		Apply Lemma~\ref{lem:GD} to~\eqref{eq:cutoff} and put \(t=\log Q\).
		Since \(D\) is fixed, the total error after summation over \(d\mid D\)
		is still \(O_{P,n}(Q^{-\delta})\). Thus
		\begin{equation}\label{eq:main}
			\begin{aligned}
				S_Q(n)
				&=\sum_{d\mid D}\mu(d)R_D(t-\log d)+O_{P,n}(Q^{-\delta})\\
				&=\left(\prod_{p\mid D}\nabla_{\log p}\right)R_D(t)
				+O_{P,n}(Q^{-\delta}).
			\end{aligned}
		\end{equation}
		When \(D=1\), the empty product of operators is the identity.
		For \(j\ge1\), the polynomial \(\nabla_h t^j\) has leading term
		\(jh\,t^{j-1}\), and the difference of a constant vanishes. Hence,
		if \(k\le r\), the polynomial in~\eqref{eq:main} has degree \(r-k\)
		and leading term
		\[
		\frac{t^{r-k}}{(r-k)!\,C_P}
		\prod_{p\mid P(n)}
		\left[\left(1-\frac{\rho(p)}p\right)\log p\right].
		\]
		Its coefficient is strictly positive. If \(k<r\), then
		\(S_Q(n)\to+\infty\). If \(k=r\), the difference is constant and
		equals the finite positive value in the theorem. If \(k>r\), the
		differences annihilate the polynomial, so that
		\(S_Q(n)=O_{P,n}(Q^{-\delta})\to0\). This proves all three assertions
		for the series~\eqref{eq:S} summed in increasing order of denominator.
	\end{proof}
	
	By~\eqref{eq:euler} and Lemma~\ref{lem:B}, for fixed \(n\) with
	\(P(n)\ne0\), as \(s\to0^+\) we have
	\[
	\Sp(n;s)\sim\frac{s^{\omega(P(n))-r}}{C_P}
	\prod_{p\mid P(n)}\left[\left(1-\frac{\rho(p)}p\right)\log p\right].
	\]
	Consequently, \(\lim_{s\to0^+}\Sp(n;s)=\Sp(n)\), and
	\[
	\omega(P(n))=r+\lim_{s\to0^+}\frac{\log\Sp(n;s)}{\log s}.
	\]
	
	\section{Applications to prime values of polynomials}\label{sec:examples}
	
	Suppose that \(P=P_1\cdots P_r\) has no fixed prime divisor, where
	the \(P_j\in\ZZ[x]\) are nonconstant primitive polynomials with
	positive leading coefficients, irreducible over \(\QQ\) and pairwise
	nonassociate. We call a positive integer \(n\) a \emph{prime point}
	if all the \(P_j(n)\) are prime. Write
	\[
	\pi_P(N)=\#\{1\le n\le N:P_1(n),\ldots,P_r(n)
	\text{ are all prime}\}.
	\]
	
	If the values \(P_j(n)\) are greater than \(1\) and pairwise coprime,
	then
	\[
	\omega(P(n))=\sum_{j=1}^r\omega(P_j(n))\ge r,
	\]
	with equality if and only if each \(P_j(n)\) is a prime power.
	Under these hypotheses, Theorem~\ref{thm:main} gives
	\begin{equation}\label{eq:quad}
		\Sp(n)=
		\begin{cases}
			C_P^{-1}\displaystyle\prod_{j=1}^r
			\left[\left(1-\dfrac{\rho(p_j)}{p_j}\right)\log p_j\right],
			& P_j(n)=p_j^{k_j}\ \text{for all }j,\\[7pt]
			0,&\text{otherwise},
		\end{cases}
	\end{equation}
	where the \(p_j\) are distinct primes and the \(k_j\) are positive
	integers.
	
	In general, the values of different factors may share a prime divisor,
	and higher prime powers may contribute to the pointwise limit.
	To bound \(\pi_P(N)\) from above, we can work directly with the
	truncated exponential sum. Once we exclude points at which some
	\(P_j(n)\) is a small prime, the truncated sum takes the same value
	at every remaining prime point.
	
	\begin{theorem}\label{thm:upper}
		Let \(P=P_1\cdots P_r\) satisfy the hypotheses above. For fixed \(P\),
		as \(N\to\infty\),
		\[
		\pi_P(N)\le\bigl(2^r r!\,C_P+o_P(1)\bigr)\frac{N}{(\log N)^r}.
		\]
	\end{theorem}
	
	\begin{proof}
		Let \(N\ge2\) and \(Q\ge1\). We use \(S_Q\) and \(G(Q)\) as in
		Section~\ref{sec:proof}. By Lemma~\ref{lem:A}, \(A_P(q,n)=g(q)\)
		whenever \((q,P(n))=1\). Hence, if every \(P_j(n)\) is a prime
		greater than \(Q\), then
		\[
		S_Q(n)=G(Q).
		\]
		For each prime \(p\le Q\) and each \(j\), the equation \(P_j(n)=p\)
		has at most \(\deg P_j\) integer solutions. This leaves at most
		\(Q\sum_{j=1}^r\deg P_j=Q\deg P\) exceptional prime points. Since
		\(G(Q)\ge g(1)=1\), we obtain
		\begin{equation}\label{eq:sieve-majorant}
			\pi_P(N)\le Q\deg P
			+\frac{1}{G(Q)^2}\sum_{1\le n\le N}|S_Q(n)|^2.
		\end{equation}
		
		We first compute the mean square over a complete period.
		Lemma~\ref{lem:A} gives
		\[
		\begin{aligned}
			\frac1p\sum_{n\bmod p}A_P(p,n)&=0,\\
			\frac1p\sum_{n\bmod p}|A_P(p,n)|^2
			&=\frac{\rho(p)+(p-\rho(p))u_p^2}{p}=u_p.
		\end{aligned}
		\]
		Let \(L=[q,d]\) be the least common multiple of \(q\) and \(d\).
		By the Chinese remainder theorem,
		\[
		\frac1L\sum_{n\bmod L}A_P(q,n)\overline{A_P(d,n)}
		=\ind_{q=d}\,g(q).
		\]
		Indeed, if \(q\) and \(d\) are distinct and squarefree, some prime
		divides exactly one of them, and the corresponding local average
		vanishes. If \(q=d\) is squarefree, the product of the local mean
		squares is \(g(q)\). If either denominator has a square factor, both
		sides vanish.
		
		To estimate the contribution of an incomplete period, put
		\[
		M(q)=\sum_{n\bmod q}|A_P(q,n)|.
		\]
		The value of \(A_P(p,n)\) is \(-1\) on \(\rho(p)\) residue classes
		and \(u_p\) on the remaining classes. Thus
		\(M(p)=\rho(p)+(p-\rho(p))u_p=2\rho(p)\). By the Chinese remainder
		theorem and the multiplicativity of \(A_P(q,n)\) in \(q\),
		\[
		M(q)=\mu^2(q)\prod_{p\mid q}2\rho(p)
		\le 2^{\omega(q)}qg(q).
		\]
		If \(q\) is squarefree, every factorization \(q=ab\) satisfies
		\((a,b)=1\), so \(\sum_{ab=q}g(a)g(b)=2^{\omega(q)}g(q)\).
		Otherwise \(g(q)=0\). Since \(g\ge0\),
		\[
		\begin{aligned}
			\sum_{q\le Q}M(q)
			&\le Q\sum_{q\le Q}2^{\omega(q)}g(q)\\
			&\le Q\sum_{ab\le Q}g(a)g(b)\le QG(Q)^2.
		\end{aligned}
		\]
		
		Write \(H_{q,d}(n)=A_P(q,n)\overline{A_P(d,n)}\).
		For each residue class modulo \(L\), the number of representatives
		in the interval \(1\le n\le N\) differs from \(N/L\) by at most \(1\).
		Since the map \mbox{\(b\bmod L\mapsto(b\bmod q,b\bmod d)\)} is injective,
		\[
		\begin{aligned}
			\left|\sum_{1\le n\le N}H_{q,d}(n)-N\ind_{q=d}\,g(q)\right|
			&\le\sum_{b\bmod L}|H_{q,d}(b)|\\
			&\le M(q)M(d).
		\end{aligned}
		\]
		Summing over \(q,d\le Q\) gives
		\begin{equation}\label{eq:sieve-moment}
			\left|\sum_{1\le n\le N}|S_Q(n)|^2-NG(Q)\right|
			\le\left(\sum_{q\le Q}M(q)\right)^2\le Q^2G(Q)^4.
		\end{equation}
		Substituting~\eqref{eq:sieve-moment} into~\eqref{eq:sieve-majorant} yields
		\begin{equation}\label{eq:finite-upper}
			\pi_P(N)\le Q\deg P+\frac{N}{G(Q)}+Q^2G(Q)^2.
		\end{equation}
		
		By Lemma~\ref{lem:GD} with \(D=1\),
		\[
		G(Q)\sim\frac{(\log Q)^r}{r!\,C_P}.
		\]
		Choose \(Q=\sqrt N/(\log N)^{2r}\). Then
		\(\log Q\sim\tfrac12\log N\), and
		\[
		Q\deg P+Q^2G(Q)^2=o\left(\frac{N}{(\log N)^r}\right).
		\]
		The main term on the right of~\eqref{eq:finite-upper} is therefore
		\[
		\frac{N}{G(Q)}\sim 2^r r!\,C_P\,\frac{N}{(\log N)^r},
		\]
		as claimed.
	\end{proof}
	
	\section{Discussion}\label{sec:discussion}
	
	\subsection{Rational frequencies and mean-square approximation}
	
	Let \(\TT=\RR/\ZZ\) and \(e_\alpha(n)=e(n\alpha)\) for \(\alpha\in\TT\).
	For a sequence \(F\) on the integers, put
	\[
	\mathcal M_X(F)=\frac1X\sum_{1\le n\le X}F(n),\qquad
	\|F\|_{B^2}^2=\limsup_{X\to\infty}\mathcal M_X(|F|^2).
	\]
	We identify sequences at distance zero in the Besicovitch seminorm
	\(\|\cdot\|_{B^2}\). By finite Fourier inversion, periodic sequences
	are precisely the finite exponential sums with rational frequencies.
	Since
	\(\mathcal M_X(e_\alpha\overline{e_\beta})\to\ind_{\alpha=\beta}\),
	the sums corresponding to different reduced denominators are orthogonal.
	
	For \(s>0\), set \(\Sp(n;s)=0\) at the integer zeros of \(P\).
	Write
	\[
	S_Q(n;s)=\sum_{q\le Q}q^{-s}A_P(q,n),\qquad
	V_Q=\operatorname{span}\{e_{a/q}:1\le a\le q\le Q,\ (a,q)=1\}.
	\]
	
	\begin{samepage}
		\begin{theorem}\label{thm:freq}
			For each fixed \(s>0\) and each reduced fraction \(a/q\),
			\begin{align}
				\lim_{X\to\infty}\mathcal M_X\left(\Sp(n;s)e\left(-\frac{an}q\right)\right)
				&=q^{-s}f(a,q),\label{eq:freq}\\
				\lim_{X\to\infty}\mathcal M_X\bigl(|\Sp(n;s)|^2\bigr)
				&=\sum_{q\ge1}q^{-2s}\sumred{q}|f(a,q)|^2
				=B_P(2s).\label{eq:second}
			\end{align}
			For \(Q\ge1\) and \(U\in V_Q\),
			\begin{equation}\label{eq:approx}
				\lim_{X\to\infty}\mathcal M_X\bigl(|\Sp(n;s)-U(n)|^2\bigr)
				=\sum_{q>Q}\frac{g(q)}{q^{2s}}+\|S_Q(\cdot;s)-U\|_{B^2}^2.
			\end{equation}
		\end{theorem}
	\end{samepage}
	
	\begin{proof}
		The mean square over a period computed in the proof of
		Theorem~\ref{thm:upper}, together with Parseval's identity, gives
		\[
		\sumred{q}|f(a,q)|^2=\frac1q\sum_{b\bmod q}|A_P(q,b)|^2=g(q).
		\]
		Let \(m_y=\prod_{p\le y}p\) and consider the periodic exponential sum
		\[
		U_y(n;s)=\prod_{p\le y}(1+p^{-s}A_P(p,n))
		=\sum_{q\mid m_y}q^{-s}A_P(q,n).
		\]
		By Lemma~\ref{lem:A}, only squarefree denominators contribute.
		For \(y\ge Q\), \(S_Q(\cdot;s)\) is the orthogonal projection of
		\(U_y(\cdot;s)\) onto \(V_Q\). Consequently,
		\[
		\|U_y(\cdot;s)-U\|_{B^2}^2
		=\sum_{\substack{q\mid m_y\\q>Q}}\frac{g(q)}{q^{2s}}
		+\|S_Q(\cdot;s)-U\|_{B^2}^2.
		\]
		
		It remains to prove that \(U_y(\cdot;s)\) converges to \(\Sp(\cdot;s)\)
		in mean square. By~\eqref{eq:B}, every finite partial product is
		bounded by \(B_P(s)\). For \(P(n)\ne0\), inserting the remaining
		factors one at a time yields
		\[
		|\Sp(n;s)-U_y(n;s)|
		\le B_P(s)\left(\sum_{p>y}u_pp^{-s}
		+\sum_{\substack{p>y\\p\mid P(n)}}p^{-s}\right).
		\]
		For \(y<p\le X\), at most \(\rho(p)(X/p+1)\) integers \(1\le n\le X\)
		satisfy \(p\mid P(n)\). If \(P(n)\ne0\), the bound
		\(|P(n)|\ll_P X^{\deg P}\) shows that \(P(n)\) has at most \(O_P(1)\)
		prime divisors greater than \(X\). Accounting also for the finitely
		many zeros of \(P\), we obtain
		\[
		\mathcal M_X(|\Sp-U_y|)
		\ll_{P,s}\sum_{p>y}p^{-1-s}+X^{-s}+X^{-1}.
		\]
		Since both functions are bounded by \(B_P(s)\), it follows that
		\[
		\|\Sp(\cdot;s)-U_y(\cdot;s)\|_{B^2}^2
		\ll_{P,s}\sum_{p>y}p^{-1-s}\longrightarrow0.
		\]
		For fixed \(U\), the triangle inequality gives
		\[
		\left|\mathcal M_X(|\Sp-U|^2)^{1/2}
		-\mathcal M_X(|U_y-U|^2)^{1/2}\right|
		\le\mathcal M_X(|\Sp-U_y|^2)^{1/2}.
		\]
		Letting \(X\to\infty\) and then \(y\to\infty\) gives~\eqref{eq:approx}.
		Taking \(U=0\) yields~\eqref{eq:second}. For \(y\ge q\), the coefficient
		of \(U_y\) at \(a/q\) is \(q^{-s}f(a,q)\). By Cauchy--Schwarz, the
		limit superior of the absolute error in the mean when we replace
		\(U_y\) by \(\Sp\) is at most \(\|\Sp-U_y\|_{B^2}\).
		This proves~\eqref{eq:freq}.
	\end{proof}
	
	Equation~\eqref{eq:approx} shows that \(S_Q(\cdot;s)\) is the best
	mean-square approximation to \(\Sp(\cdot;s)\) in \(V_Q\).
	For fixed \(s>0\), the squared error is the tail of the series for
	\(B_P(2s)\) and tends to zero as \(Q\to\infty\). If instead \(Q\)
	is fixed and \(s\to0^+\), Lemma~\ref{lem:B} gives
	\[
	\frac{\|S_Q(\cdot;s)\|_{B^2}^2}{\|\Sp(\cdot;s)\|_{B^2}^2}
	=\frac{\sum_{q\le Q}g(q)q^{-2s}}{B_P(2s)}
	\sim C_P G(Q)(2s)^r.
	\]
	Thus the coefficient at each fixed rational frequency has a finite
	limit, while the fraction of the total energy carried by any fixed
	range of denominators tends to zero.
	
	\subsection{Interchanging limits and counting prime values}\label{sec:limits}
	
	Return to the polynomials of Section~\ref{sec:examples}. Let
	\(\mathcal P_P\) be the set of prime points,
	\(\Delta=\prod_{j=1}^r\deg P_j\), and let \(\pi_P(X;m,b)\) count
	the prime points up to \(X\) that are congruent to \(b\pmod m\).
	To exclude common prime divisors of the values of different factors, put
	\[
	R=\prod_{i<j}|\Res(P_i,P_j)|,\qquad D=\prod_{p\mid R}p.
	\]
	For \(r=1\), we have \(D=1\). Choose \(N_0\) so that \(P_j(n)>1\)
	for all \(j\) whenever \(n\ge N_0\). If \((P(n),D)=1\), the values
	\(P_j(n)\) are pairwise coprime, since any common prime divisor
	must divide the corresponding resultant. This restriction omits only
	finitely many prime points, since at each such point some \(P_j(n)\)
	equals a prime divisor of \(D\).
	
	For \(s>0\) and \(\alpha\in\QQ/\ZZ\), write
	\[
	M(X,s;\alpha)=\frac1X
	\sum_{\substack{N_0\le n\le X\\(P(n),D)=1}}\Sp(n;s)e(-n\alpha).
	\]
	Throughout the range of summation, \(\omega(P(n))\ge r\). Hence
	\(M(X,0;\alpha)=\lim_{s\to0^+}M(X,s;\alpha)\) exists.
	
	\begin{theorem}\label{thm:limits}
		For every reduced fraction \(a/q\), we have unconditionally
		\begin{equation}\label{eq:recover}
			\lim_{s\to0^+}\lim_{X\to\infty}M(X,s;a/q)=f(a,q).
		\end{equation}
		Fix \(m\ge1\). The two limits in~\eqref{eq:recover} can be interchanged
		at all frequencies \(\alpha=h/m\), \(0\le h<m\), if and only if
		every residue class \(b\bmod m\) with \((P(b),m)=1\) satisfies
		\begin{equation}\label{eq:bhres}
			\pi_P(X;m,b)\sim\frac{C_P}{\Delta\varphi_P(m)}
			\frac{X}{(\log X)^r}.
		\end{equation}
		In particular, taking \(m=1\), the interchange of limits at frequency
		zero is equivalent to the Bateman--Horn conjecture~\cite{BH}.
	\end{theorem}
	
	\begin{proof}
		Fix \(s>0\). The indicator of the coprimality condition modulo \(D\)
		is a finite linear combination of additive characters, so~\eqref{eq:freq}
		implies that \(M(X,s;a/q)\) has a limit as \(X\to\infty\).
		Write \(\gamma_D(s)=\lim_{X\to\infty}M(X,s;0)\).
		In the periodic approximation of Theorem~\ref{thm:freq}, take \(y\)
		large enough that \(D\mid m_y\). For \(p\nmid D\), the local average
		is \(1\). For \(p\mid D\), including the indicator of \(p\nmid P(n)\)
		gives the local average \((1-\rho(p)/p)(1+u_pp^{-s})\).
		By the Chinese remainder theorem and the nonnegativity of \(\Sp(n;s)\),
		\[
		\begin{aligned}
			\left|\lim_{X\to\infty}M(X,s;a/q)-q^{-s}f(a,q)\right|
			&\le 1-\gamma_D(s)\\
			&=1-\prod_{p\mid D}
			\left(1-\frac{\rho(p)}p(1-p^{-s})\right)
			\longrightarrow0
		\end{aligned}
		\]
		as \(s\to0^+\). The inequality follows from \(|e(-an/q)|=1\).
		The right-hand side is the limiting mean weight removed by the
		coprimality condition. This proves~\eqref{eq:recover}.
		
		Now let \(s\to0^+\) first. By pairwise coprimality, the weight is
		nonzero precisely when \(P_j(n)=p_j^{k_j}\) for every \(j\).
		Each such weight is \(O_P((\log X)^r)\). We first bound the
		contribution of higher prime powers. Fix \(F=P_j\) and \(d=\deg F\).
		If \(F(n)=p^k\) with \(k>d\), then
		\(p\ll_F X^{d/(d+1)}\) and \(k\ll_F\log X\). Each pair \((p,k)\)
		gives at most \(d\) choices of \(n\).
		For fixed \(2\le k\le d\), the curve \(y^k=F(x)\) has degree \(d\)
		and is absolutely irreducible. Indeed, at any simple root \(\beta\)
		of \(F\), Eisenstein's criterion applies to the polynomial in \(y\)
		with prime element \(x-\beta\). The integer points in question lie
		in a square of side \(O_F(X^{d/k})\). By Pila's estimate~\cite{Pila},
		their number is \(O_F(X^{1/k}(\log X)^{2d+3})\).
		It follows that the total weight of terms with at least one \(k_j\ge2\)
		is \(o(X)\) before division by \(X\).
		
		The remaining nonzero terms come from prime points. By
		Theorem~\ref{thm:main}, removing the factors \(1-\rho(p_j)/p_j\)
		from the weights introduces a total error of
		\(O_P(\sum_{2\le n\le X}(\log n)^r/n)=o(X)\). Hence
		\begin{equation}\label{eq:weighted}
			M(X,0;\alpha)=\frac1{C_P X}
			\sum_{\substack{n\le X\\n\in\mathcal P_P}}
			e(-n\alpha)\prod_{j=1}^r\log P_j(n)+o(1).
		\end{equation}
		
		For fixed \(m\), define two measures on \(\ZZ/m\ZZ\) by
		\[
		\eta_X(b)=\frac1{C_P X}
		\sum_{\substack{n\le X,\ n\in\mathcal P_P\\ n\equiv b\pmod m}}
		\prod_{j=1}^r\log P_j(n),\qquad
		\nu_m(b)=\frac{\ind_{(P(b),m)=1}}{\varphi_P(m)}.
		\]
		With the convention \(\widehat\eta(h)=\sum_{b\bmod m}\eta(b)e(-hb/m)\),
		we have \(M(X,0;h/m)=\widehat\eta_X(h)+o(1)\) by~\eqref{eq:weighted}.
		If \(h/m\) reduces to \(a/q\), then \(\widehat\nu_m(h)=f(a,q)\).
		Indeed, for sufficiently large \(y\), the mean of
		\(U_y(n;s)e(-hn/m)\) over a period is \(q^{-s}f(a,q)\).
		Since the factors with \(p\nmid m\) have mean \(1\), the Chinese
		remainder theorem identifies this mean with
		\[
		\frac1m\sum_{b\bmod m}e(-hb/m)\prod_{p\mid m}(1+p^{-s}A_P(p,b)).
		\]
		As \(s\to0^+\), the product tends to \(m\nu_m(b)\) by
		Lemma~\ref{lem:A}, proving the claimed identity.
		By Parseval's identity,
		\[
		\frac1m\sum_{h\bmod m}|\widehat\eta_X(h)-\widehat\nu_m(h)|^2
		=\sum_{b\bmod m}|\eta_X(b)-\nu_m(b)|^2.
		\]
		Thus the limits commute at every \(h/m\) if and only if
		\(\eta_X(b)\to\nu_m(b)\) for each \(b\).
		
		If \((P(b),m)>1\), some prime \(p\mid m\) divides \(P(b)\).
		At any prime point in this class, some \(P_j(n)\) must equal \(p\),
		so there are only finitely many such points. If \((P(b),m)=1\), the
		weights \(\prod_j\log P_j(n)\) are positive and asymptotic to
		\(\Delta(\log n)^r\). The required convergence is therefore equivalent
		to \(W_b(X)\sim C_P X/(\Delta\varphi_P(m))\), where \(W_b(X)\) is
		the sum of \((\log n)^r\) over the same prime points. Partial summation
		gives
		\[
		\pi_P(X;m,b)=\frac{W_b(X)}{(\log X)^r}
		+r\int_2^X\frac{W_b(t)}{t(\log t)^{r+1}}\,dt+O(1).
		\]
		The integral is \(O_P(X/(\log X)^{r+1})\), yielding~\eqref{eq:bhres}.
		Conversely, applying partial summation to~\eqref{eq:bhres} with weight
		\((\log t)^r\) gives an integral of order \(O_P(X/\log X)\) and
		recovers the asymptotic formula for \(W_b\).
	\end{proof}
	
	\subsection{A limiting distribution on the circle and rational translations}
	\label{sec:spectrum}
	
	For the rest of the paper, take \(P(x)=x^2+1\) and abbreviate
	\(\Sp\) to \(\mathfrak S\). For \(n\ne0\), the value \(n^2+1\)
	lies strictly between consecutive squares, and Lebesgue's theorem~\cite{Lebesgue}
	rules out higher powers. Thus~\eqref{eq:quad} gives
	\(\mathfrak S(n)>0\) exactly when \(n^2+1\) is prime. We now realize
	these weights as Fourier coefficients of a distribution on the circle.
	
	Equip \(\TT\) with normalized Haar
	measure \(dx\), and use the convention
	\(\widehat V(n)=\langle V,e(-n\,\cdot\,)\rangle\).
	Regard each \(a/q\) as a point on the circle and group the point
	masses by reduced denominator. For \(s>0\), put
	\begin{equation}\label{eq:spectrum}
		T_s=\sum_{q\ge1}q^{-s}\sumred{q}f(a,q)\delta_{a/q},
		\qquad \widetilde T_s=T_s-B_P(s)\,dx,
	\end{equation}
	where \(\langle\delta_x,g\rangle=g(x)\). The estimates in
	Section~\ref{sec:proof} give
	\[
	\sum_{q\ge1}q^{-s}|A_P(q,n)|
	\le B_P(s)2^{\omega(n^2+1)}\le B_P(s)(n^2+1).
	\]
	For a smooth test function \(g\), the rapid decay of \(\widehat g(n)\)
	allows us to insert its Fourier expansion and interchange the sums
	over \(n\) and \(q\). We obtain
	\[
	\langle T_s,g\rangle=\sum_n\widehat g(n)\mathfrak S(n;s).
	\]
	By evenness, \(\widehat T_s(n)=\mathfrak S(n;s)\). Since
	\(\mathfrak S(0;s)=B_P(s)\), subtracting \(B_P(s)\,dx\) removes
	exactly the constant Fourier mode of \(T_s\).
	
	For \(n\ne0\), choose any prime \(p\mid n^2+1\).
	For \(0<s\le1\), equation~\eqref{eq:euler} and Lemma~\ref{lem:B} give
	\[
	0\le\mathfrak S(n;s)\le B_P(s)(1-p^{-s})
	\le sB_P(s)\log p\ll\log(2+|n|).
	\]
	For every \(\varepsilon>0\), the series
	\(\sum_{n\ne0}|n|^{-1-2\varepsilon}\log^2(2+|n|)\) converges.
	By dominated convergence and~\eqref{eq:quad}, as \(s\to0^+\) the
	distributions \(\widetilde T_s\) converge in
	\(H^{-1/2-\varepsilon}(\TT)\) to an even distribution \(T\) with
	\begin{equation}\label{eq:support}
		\widehat T(n)=
		\begin{cases}
			C_P^{-1}\left(1-\dfrac{\rho(p)}p\right)\log p,
			&\text{if }p=n^2+1\text{ is prime},\\[5pt]
			0,&\text{otherwise}.
		\end{cases}
	\end{equation}
	In particular, \(T\) is positive definite. For a smooth function \(h\),
	write \(h^*(x)=\overline{h(-x)}\). By evenness,
	\[
	\langle T,h*h^*\rangle=\sum_n\widehat T(n)|\widehat h(n)|^2\ge0.
	\]
	
	\begin{theorem}\label{thm:arcs}
		If there are only finitely many primes of the form \(n^2+1\), then
		\(T\) is a trigonometric polynomial. If there are infinitely many,
		then \(T\) cannot be represented by a finite complex measure on any
		nonempty open arc. In particular, \(\singsupp T=\TT\) in this case.
	\end{theorem}
	
	\begin{proof}
		The first assertion follows immediately from~\eqref{eq:support}.
		If there are infinitely many prime values, then
		\(\widehat T(n)\sim(2/C_P)\log n\) along the corresponding positive
		integers \(n\). The Fourier coefficients of a finite complex measure
		are bounded, so no such measure represents \(T\) on the whole circle.
		We use rational translations to extend any local representation by a
		measure to the entire circle.
		
		Let \(U\) be a nonempty open arc. Remove from \(T\) the finitely many
		harmonics with \(n^2+1\le z\), and denote the resulting distribution
		by \(T_{>z}\). Put
		\[
		Q=\prod_{\substack{p\le z\\\rho(p)>0}}p,\qquad
		A_Q=\{b\bmod Q:(b^2+1,Q)=1\},\qquad m=|A_Q|.
		\]
		By~\eqref{eq:support}, all frequencies of \(T_{>z}\) with nonzero
		coefficients lie in \(A_Q\) modulo \(Q\). By the definition of \(C_P\),
		\[
		\frac mQ=\prod_{p\le z}\left(1-\frac{\rho(p)}p\right)
		=(C_P+o(1))\prod_{p\le z}\left(1-\frac1p\right)\longrightarrow0,
		\]
		since the reciprocal of the last product is at least
		\(\sum_{k\le z}1/k\). We can therefore fix \(z\) so that \(m/Q<|U|\).
		
		Write \((\tau V)(x)=V(x+1/Q)\). Suppose that \(V\) is a periodic
		distribution whose Fourier coefficients vanish unless
		\(n\bmod Q\in A_Q\). Grouping the frequencies into residue
		classes modulo \(Q\) gives
		\[
		V=\sum_{b\in A_Q}V_b,\qquad
		V_b=\frac1Q\sum_{j=0}^{Q-1}e(-bj/Q)\tau^j V,\qquad
		\tau V_b=e(b/Q)V_b.
		\]
		Here \(V_b\) is the Fourier projection of \(V\) onto the frequency
		class \(b+Q\ZZ\). Write
		\[
		\prod_{b\in A_Q}(X-e(b/Q))=\sum_{j=0}^m c_jX^j,\qquad c_m=1.
		\]
		Substituting \(\tau\) for \(X\) gives an operator that annihilates
		each \(V_b\). Hence
		\begin{equation}\label{eq:shiftrec}
			V(x+m/Q)=-\sum_{j=0}^{m-1}c_j V(x+j/Q).
		\end{equation}
		Lift \(U\) to an interval \((a,b)\). For \(a<x<b-(m-1)/Q\),
		the right-hand side uses only the restriction of \(V\) to \((a,b)\),
		and the left-hand side determines its restriction to
		\((a+m/Q,b+1/Q)\). Since these intervals overlap, each step extends
		the interval to the right by \(1/Q\). At most \(Q\) steps cover the
		circle.
		
		If \(T\) were represented by a finite complex measure on \(U\), so
		would \(T_{>z}\). By~\eqref{eq:shiftrec}, finitely many translations
		and linear combinations would extend this property to the whole
		circle, contradicting the unboundedness of the coefficients.
		A smooth function defines a finite measure on any smaller arc with
		compact closure in its domain. The singular support of \(T\) must
		therefore be the entire circle.
	\end{proof}
	
	For example, if \(z=5\), then \(Q=10\) and \(A_Q=\{0,4,6\}\).
	With \(V=T_{>5}\), the recurrence becomes
	\[
	V(x+3/10)=V(x)+\frac{\sqrt5-1}{2}
	\bigl(V(x+1/10)-V(x+2/10)\bigr).
	\]
	
	Now let \(V\) be a trigonometric polynomial whose frequencies modulo
	\(Q\) all lie in \(A_Q\). The decomposition above gives
	\[
	(\tau^j V)_{0\le j<m}=B(V_b)_{b\in A_Q},\qquad
	B=(e(jb/Q))_{0\le j<m,\ b\in A_Q}.
	\]
	The numbers \(e(b/Q)\) are distinct, so the Vandermonde matrix \(B\)
	is invertible. Orthogonality of characters gives
	\[
	\sum_{j=0}^{Q-1}|V(x+j/Q)|^2
	=Q\sum_{b\in A_Q}|V_b(x)|^2
	\le Q\|B^{-1}\|_{2\to2}^2\sum_{j=0}^{m-1}|V(x+j/Q)|^2.
	\]
	Choose an interval \(I\) of length \(1/Q\) such that
	\(I+j/Q\subset U\) for \(0\le j<m\). Integrate over \(x\in I\).
	The intervals on the left cover the circle, and those on the right
	have pairwise disjoint interiors. We conclude that
	\begin{equation}\label{eq:arcLp}
		\|V\|_{L^2(\TT)}\le C_U\|V\|_{L^2(U)},\qquad
		C_U=\sqrt Q\,\|B^{-1}\|_{2\to2}.
	\end{equation}
	Once \(z\) has been chosen in terms of \(U\), this constant is
	independent of the highest frequency of \(V\).
	
	\subsection{Littlewood--Paley decomposition and local energy}\label{sec:bands}
	
	Let \(w\in C_c^\infty(\RR)\) be a nonnegative, real-valued even
	function supported in \(1/2<|u|<2\). For a positive integer \(N\),
	define
	\[
	\Psi_{N,w}(x)=\sum_{n\in\ZZ}w(n/N)e(nx),\qquad
	\Delta_{N,w}T=T*\Psi_{N,w}.
	\]
	The Fourier multiplier of \(\Delta_{N,w}\) is \(w(n/N)\).
	Fix a nonempty open arc \(U\) and choose \(z\) as in the proof of
	Theorem~\ref{thm:arcs}. For \(N>2\sqrt z\), we have
	\(\Delta_{N,w}T=\Delta_{N,w}T_{>z}\). By~\eqref{eq:arcLp} and
	Parseval's identity,
	\begin{equation}\label{eq:arcenergy}
		\int_U|\Delta_{N,w}T(x)|^2\,dx
		\asymp_U \|\Delta_{N,w}T\|_2^2
		=\sum_n w(n/N)^2\widehat T(n)^2.
	\end{equation}
	Since the Fourier coefficients are nonnegative, equality holds in
	the triangle inequality at the origin. Thus
	\begin{equation}\label{eq:peak}
		\|\Delta_{N,w}T\|_\infty=(\Delta_{N,w}T)(0)
		=\sum_n w(n/N)\widehat T(n).
	\end{equation}
	In the band \(N/2<|n|<2N\), every nonzero \(\widehat T(n)\) equals
	\((2/C_P)\log N+O(1)\) by~\eqref{eq:support}. By
	Theorem~\ref{thm:upper}, there are at most
	\(2\pi_P(2N)\ll N/\log N\) such frequencies.
	Substitution into~\eqref{eq:arcenergy} and~\eqref{eq:peak} yields
	\[
	\|\Delta_{N,w}T\|_2^2\ll_w N\log N,\qquad
	\|\Delta_{N,w}T\|_\infty\ll_w N.
	\]
	
	To compare different scales, choose a smooth, real-valued even function
	\(\chi\) that is nonincreasing on the positive half-line, equals \(1\)
	for \(|u|\le5/4\), and vanishes for \(|u|\ge7/4\).
	Set \(\psi(u)=\chi(u)-\chi(2u)\). Then \(\psi\) satisfies the support
	condition above, \(\psi(1)=1\), and
	\[
	\sum_{j\ge0}\psi(n/2^j)=1\qquad(n\in\ZZ\setminus\{0\}).
	\]
	The sum telescopes, and for each \(n\) at most two terms are nonzero.
	Since \(\widehat T(0)=0\), we have \(T=\sum_{j\ge0}\Delta_{2^j,\psi}T\)
	in the sense of distributions.
	
	\begin{proposition}\label{prop:critical}
		Suppose \(\pi_P\) is unbounded and let
		\(\theta=\limsup_{X\to\infty}\log\pi_P(X)/\log X\).
		At every point \(x_0\), the critical Sobolev exponent of \(T\) is
		\[
		\sup\{\sigma:T\text{ belongs to }H^\sigma
		\text{ in a neighborhood of }x_0\}=-\theta/2.
		\]
	\end{proposition}
	
	\begin{proof}
		Local membership in \(H^\sigma\) at \(x_0\) means that there is a
		neighborhood of \(x_0\) on which multiplication by any compactly
		supported smooth test function gives an element of \(H^\sigma(\TT)\).
		Translations and multiplication by smooth functions preserve local
		\(H^\sigma\) regularity. As in the proof of Theorem~\ref{thm:arcs},
		we can start with any open arc, remove finitely many low frequencies,
		and use~\eqref{eq:shiftrec} to extend the interval step by step.
		This propagates regularity around the circle. A smooth partition of
		unity then gives \(T\in H^\sigma(\TT)\). The converse follows from
		the boundedness of multiplication by smooth functions.
		
		Put \(E_N=\|\Delta_{N,\psi}T\|_2^2\). Since
		\(1/2\le\sum_{j\ge0}\psi(n/2^j)^2\le1\) for \(n\ne0\), Parseval's
		identity gives
		\[
		\|T\|_{H^\sigma(\TT)}^2
		:=\sum_n(1+n^2)^\sigma|\widehat T(n)|^2
		\asymp_\sigma\sum_{j\ge0}2^{2j\sigma}E_{2^j}.
		\]
		If \(2\sigma+\theta<0\), choose \(\delta>0\) so that
		\(2\sigma+\theta+\delta<0\). By~\eqref{eq:support}, for all
		sufficiently large \(j\),
		\[
		E_{2^j}\ll j^2\pi_P(2^{j+1})\ll_\delta j^2 2^{j(\theta+\delta)}.
		\]
		The series therefore converges. Conversely, if the norm is finite,
		then \(\sigma<0\), since the nonzero coefficients tend to infinity.
		Moreover, \(\|T\|_{H^\sigma}^2\gg_\sigma X^{2\sigma}\pi_P(X)\),
		and hence \(\theta\le-2\sigma\).
	\end{proof}
	
	If \(\pi_P\) is bounded, then \(T\) is a trigonometric polynomial
	and the critical exponent is \(+\infty\) at every point.
	If~\eqref{eq:bhres} holds for \(m=1\), then \(\theta=1\).
	The number of prime points in \(X<n\le2X\) is then asymptotic to
	\(C_P X/(2\log X)\). By~\eqref{eq:support}, the contribution of
	these frequencies to the squared \(H^{-1/2}\) norm is
	\(\asymp\log X\). Thus the critical exponent is \(-1/2\), and
	the norm diverges at the endpoint.
	
	\subsection{Frequency localization and rational exponential sums}
	
	To express the localized exponential sums in terms of the sums over
	roots in~\eqref{eq:f}, we first convolve \(T_s\) with the kernel
	\(\Psi_{N,w}\) and then let \(s\) tend to zero with the frequency
	scale. Set \(s_N=N^{-2}\) and define
	\begin{equation}\label{eq:band}
		\begin{aligned}
			F_{N,w}(x)&=(T_{s_N}*\Psi_{N,w})(x)\\
			&=\sum_{q\ge1}q^{-s_N}\sumred{q}
			f(a,q)\Psi_{N,w}(x-a/q).
		\end{aligned}
	\end{equation}
	Since \(w(0)=0\), the constant distribution in~\eqref{eq:spectrum}
	makes no contribution to this convolution. Moreover,
	\(\widehat{F_{N,w}}(n)=w(n/N)\mathfrak S(n;s_N)\ge0\), so
	\(\|F_{N,w}\|_\infty=F_{N,w}(0)\).
	
	\begin{lemma}\label{lem:band}
		Let \(b(s)=C_PsB_P(s)\). Then \(b(s)\to1\) as \(s\to0^+\), and
		\begin{equation}\label{eq:banderror}
			\|F_{N,w}-b(s_N)\Delta_{N,w}T\|_\infty
			\ll_w\frac{(\log N)^2}{N}.
		\end{equation}
	\end{lemma}
	
	\begin{proof}
		The first assertion follows from Lemma~\ref{lem:B}.
		Put \(s=s_N\) and suppose that \(N/2<|n|<2N\).
		If \(n^2+1\) is composite, Section~\ref{sec:spectrum} shows that it
		has at least two distinct prime divisors \(p_1,p_2\). In this case
		\(\widehat T(n)=0\), and
		\[
		0\le\mathfrak S(n;s)\le B_P(s)(1-p_1^{-s})(1-p_2^{-s})
		\ll s(\log N)^2.
		\]
		If \(p=n^2+1\) is prime, then~\eqref{eq:euler} and~\eqref{eq:support}
		give
		\[
		\begin{aligned}
			\mathfrak S(n;s)
			&=b(s)\widehat T(n)
			\frac{1-p^{-s}}{s\log p}\frac{1+u_p}{1+u_pp^{-s}}\\
			&=b(s)\widehat T(n)+O\bigl(s(\log N)^2\bigr).
		\end{aligned}
		\]
		In either case, the error at each frequency is \(O(s(\log N)^2)\).
		Multiplying by \(w(n/N)e(nx)\) and summing over the \(O(N)\)
		frequencies proves the estimate.
	\end{proof}
	
	\begin{theorem}\label{thm:band}
		Fix a nonempty open arc \(U\), and let \(\psi\) be the function
		chosen in Section~\ref{sec:bands}. The existence of infinitely many
		primes of the form \(n^2+1\) is equivalent to each of the conditions
		\begin{equation}\label{eq:bandinf}
			\limsup_{N\to\infty}F_{N,\psi}(0)>0,\qquad
			\limsup_{N\to\infty}\int_U|F_{N,\psi}(x)|^2\,dx>0.
		\end{equation}
		The Bateman--Horn asymptotic for \(x^2+1\) is equivalent to the
		validity, for every \(w\) as above, of the peak formula
		\begin{equation}\label{eq:fullband}
			\lim_{N\to\infty}\frac{\|F_{N,w}\|_\infty}{N}
			=\int_{\RR}w(u)\,du.
		\end{equation}
		It is also equivalent to the validity, for every such \(w\), of the
		mean-square formula
		\begin{equation}\label{eq:fullenergy}
			\lim_{N\to\infty}\frac{\|F_{N,w}\|_2^2}{N\log N}
			=\frac{2}{C_P}\int_{\RR}w(u)^2\,du.
		\end{equation}
	\end{theorem}
	
	\begin{proof}
		If there are only finitely many prime values, then
		\(\Delta_{N,\psi}T\) is identically zero for all sufficiently large
		\(N\). By~\eqref{eq:banderror}, \(F_{N,\psi}\) tends uniformly to zero.
		If there are infinitely many prime values, take \(N\) along the
		integers for which \(N^2+1\) is prime. Since \(\psi(\pm1)=1\), we may
		retain just the two frequencies \(\pm N\) in the sums
		in~\eqref{eq:peak} and~\eqref{eq:arcenergy}. Lemma~\ref{lem:band}
		then gives
		\[
		F_{N,\psi}(0)\ge\left(\frac4{C_P}+o(1)\right)\log N,\qquad
		\int_U|F_{N,\psi}(x)|^2\,dx\gg_U(\log N)^2.
		\]
		
		Put \(H(X)=\sum_{1\le n\le X}\mathfrak S(n)\).
		By Theorem~\ref{thm:limits} with \(m=1\), the Bateman--Horn conjecture
		is equivalent to \(H(X)\sim X\). On \((1/2,2)\), the peak formula
		characterizes the convergence of the measures
		\(N^{-1}\sum_{n\ge1}\mathfrak S(n)\delta_{n/N}\) against compactly
		supported smooth test functions. More precisely, by evenness,
		\eqref{eq:peak}, and~\eqref{eq:banderror}, formula~\eqref{eq:fullband}
		is equivalent to
		\begin{equation}\label{eq:weak}
			\frac1N\sum_{n\ge1}w(n/N)\mathfrak S(n)
			\longrightarrow\int_0^\infty w(u)\,du.
		\end{equation}
		If \(H(X)\sim X\), partial summation gives
		\(-N^{-1}\int_0^\infty H(Nu)w'(u)\,du\) on the left, whose limit
		is the right-hand side. Conversely, take \(\lambda=3/4\).
		On the positive half-line, approximate \(\ind_{(\lambda,1]}\) from
		above and below by nonnegative smooth functions supported in
		\((1/2,2)\), and extend them evenly. Since \(\mathfrak S(n)\ge0\),
		equation~\eqref{eq:weak} gives
		\[
		H(N)-H(\lfloor\lambda N\rfloor)=(1-\lambda)N+o(N).
		\]
		Set \(D(N)=H(N)-N\). For any \(\delta>0\) and all sufficiently large
		\(N\), we have
		\[
		|D(N)-D(\lfloor\lambda N\rfloor)|\le\delta N.
		\]
		Iterating until the remaining integer is bounded gives
		\(|D(N)|\le\delta N/(1-\lambda)+O_\delta(1)\), so \(H(N)\sim N\).
		
		Finally, the error estimate for individual frequencies in the proof
		of Lemma~\ref{lem:band} and Parseval's identity yield
		\[
		\frac{\|F_{N,w}\|_2^2}{N\log N}
		=\left(\frac4{C_P}+o(1)\right)
		\frac1N\sum_{n\ge1}w(n/N)^2\mathfrak S(n)+o(1).
		\]
		Here we used the identity
		\(\widehat T(n)^2=((2/C_P)\log N+O(1))\widehat T(n)\) within the
		band and combined the positive and negative frequencies.
		Thus~\eqref{eq:fullenergy} is equivalent to~\eqref{eq:weak} for all
		squares \(w^2\). Choose another function \(v\) of the same class that
		equals \(1\) on the support of \(w\). The identity
		\(2w=(v+w)^2-v^2-w^2\) gives~\eqref{eq:weak} for general \(w\).
	\end{proof}
	
	\subsubsection*{Poisson summation and the contribution of large denominators}
	
	Set \(x=0\) in~\eqref{eq:band}. Write
	\(\widehat w(\xi)=\int_{\RR}w(u)e(-u\xi)\,du\), and denote by
	\(\|x\|_{\TT}\) the distance from \(x\) to the nearest integer.
	Poisson summation and the rapid decay of \(\widehat w\) imply that,
	for every \(L>0\),
	\[
	\Psi_{N,w}(x)=N\sum_{k\in\ZZ}\widehat w\bigl(N(k-x)\bigr)
	\ll_{w,L}N(1+N\|x\|_{\TT})^{-L}.
	\]
	Fix \(0<\varepsilon<1\). For \(2\le q\le N^{1-\varepsilon}\) and
	\((a,q)=1\), we have \(\|a/q\|_{\TT}\ge1/q\ge N^{-1+\varepsilon}\).
	By~\eqref{eq:f} and the number of roots of \(x^2+1\) modulo a prime,
	\[
	|f(a,q)|\le\prod_{p\mid q}\frac{\rho(p)}{p-\rho(p)}\le1.
	\]
	There are at most \(N^2\) such fractions. Given \(A>0\), choose
	\(L>(A+3)/\varepsilon\). Their total contribution is then
	\(O_{w,\varepsilon,A}(N^{-A})\). Separating the term \(q=1\) gives
	\begin{align}
		F_{N,w}(0)&=N\int_{\RR}w(u)\,du+R_{N,w}(\varepsilon)
		+O_{w,\varepsilon,A}(N^{-A}),\label{eq:balance}\\
		R_{N,w}(\varepsilon)&=\sum_{q>N^{1-\varepsilon}}q^{-1/N^2}
		\sumred{q}f(a,q)\Psi_{N,w}(a/q).\notag
	\end{align}
	The infinite sum is again grouped by denominator.
	
	By~\eqref{eq:fullband} and~\eqref{eq:balance}, the Bateman--Horn
	conjecture for \(x^2+1\) is equivalent to
	\(R_{N,w}(\varepsilon)=o(N)\) for every \(w\).
	To prove the infinitude of prime values, it suffices, by~\eqref{eq:bandinf}
	and Lemma~\ref{lem:band}, to rule out the possibility that
	\begin{equation}\label{eq:cancel}
		R_{N,\psi}(\varepsilon)=-N\int_{\RR}\psi(u)\,du
		+O_{\psi,\varepsilon}\left(\frac{(\log N)^2}{N}\right)
	\end{equation}
	holds for the fixed function \(\psi\) and all sufficiently large \(N\).
	
	Positive definiteness alone cannot rule out such cancellation.
	For example, consider
	\[
	V_N=\delta_0-\tfrac12(\delta_{1/N^2}+\delta_{-1/N^2}),\qquad
	\widehat V_N(n)=1-\cos(2\pi n/N^2)\ge0.
	\]
	For \(|n|<2N\), we have \(\widehat V_N(n)\ll N^{-2}\).
	Thus \(\langle V_N,\Psi_{N,\psi}\rangle\ll_\psi N^{-1}\), even
	though the contribution of the mass at the origin is of order \(N\).
	The two rational points in this example depend on \(N\), whereas
	\eqref{eq:band} uses the same sums \(f(a,q)\) over roots at every
	scale. It remains open whether the multiplicative relations among
	these sums for coprime denominators can preclude~\eqref{eq:cancel}
	from holding for all sufficiently large \(N\).
	

\end{document}